\documentclass[11pt]{article}

\usepackage[a4paper,margin=1.1in]{geometry}
\usepackage{amsmath,amssymb,amsthm}
\usepackage{graphicx}
\usepackage[colorlinks=true,linkcolor=blue,citecolor=blue,urlcolor=blue]{hyperref}

\newtheorem{theorem}{Theorem}[section]
\newtheorem{lemma}[theorem]{Lemma}
\newtheorem{corollary}[theorem]{Corollary}
\theoremstyle{remark}
\newtheorem{remark}[theorem]{Remark}

\newcommand{\R}{\mathbb R}

\newcommand{\sgn}{\operatorname{sgn}}

\title{Solutions and Simulations of Some One-Dimensional\\Stochastic Differential Equations%
\thanks{This version differs from the article published in \emph{Asia-Pacific Financial Markets}
\textbf{17} (2010), 365--372 (DOI 10.1007/s10690-009-9109-1) as follows.
(i) The hypotheses of Theorem~\ref{thm:main} are stated in full: the domain of $H$, the
(predictable) exit time, and adaptedness of $U$; Lemma~\ref{lem:ode} gives sufficient conditions.
(ii) In Section~\ref{sec:cir} the closed-form case of the CIR model is $a=\sigma^2/4$, not $a=\sigma^2/2$;
the one-step recurrence is corrected accordingly.
(iii) Remarks~\ref{rem:pred}, \ref{rem:ds}, \ref{rem:domain} and~\ref{rem:cirw} are new, and Figure~\ref{fig:runs} is recomputed on a common Brownian path.}}

\author{F.~C.~Klebaner \and E.~Azmy\\[2pt]
{\small School of Mathematical Sciences, Monash University, Clayton Campus, Victoria 3800, Australia}}
\date{}

\begin{document}
\maketitle

\begin{abstract}
We consider a one-dimensional SDE $dX_t=\mu(X_t)\,dt+\sigma(X_t)\,dB_t$.
We give a new general formula for solutions that involves solving an associated ordinary
differential equation. Explicit solutions are obtained in cases where the ODE has explicit solutions.
This recovers the linear case but also some non-linear cases. In any case our approach leads to a new
simulation scheme that returns positive values for processes on $\R^+$, which is advantageous when
modelling prices or rates.

\medskip\noindent\textbf{Keywords.} Stochastic differential equations; Exact solutions; Simulations.
\end{abstract}

\section{Introduction}

Stochastic differential equations are used in modelling in applications such as biology and finance.
There is abundant literature on these; here we cite Chan et al.\ (1992) and Cox et al.\ (1985), who used
such models for interest rates, and Bibby and S{\o}rensen (1997) for stock prices, see also Klebaner (2005).
Recently some diffusions in finance including their simulations were studied in Albin et al.\ (2007).
There is also a rich literature on simulation of solutions of SDEs, e.g.\ Kloeden and Platen (2000).

Here we propose a solution of the one-dimensional SDE which involves a random process that solves an
associated ordinary differential equation. While this equation is often nonlinear and does not admit a
closed form solution, it still yields valuable information. For example, for positive processes, this method
allows us to simulate solutions which are always positive. This is an advantage over existing methods, as
these methods admit negative outcomes when the process is near zero.

The proposed method is akin in spirit to the Doss--Sussmann method, see e.g.\ Rogers and Williams (2000),
which considers Stratonovich SDEs (see Remark~\ref{rem:ds}). Here we give a number of explicit formulae.
Our method specialised to SDEs with the unit diffusion coefficient $dX_t=\mu(X_t)\,dt+dB_t$ yields
$X_t=B_t+U_t$, where $U_t$ solves the ordinary differential equation $U_t'=\mu(B_t+U_t)$.
This observation does not seem to be well known at present. However, it is used in Chitashvili and
Toronjadze (1981), where SDEs with unit diffusion coefficient were studied. We also show an example from
finance that allows for a closed form solution while the original SDE is not linear. Using this example, we
compare our proposed method of simulation with the exact solution. In this note we announce the method;
further results on the proposed method of solution, including higher dimensions, and results on the
simulation method are forthcoming.

\section{Exact solutions}\label{sec:exact}

Consider a one-dimensional SDE on the time interval $[0,T]$,
\begin{equation}\label{eq:sde}
dX_t=\mu(X_t)\,dt+\sigma(X_t)\,dB_t .
\end{equation}
Here $\mu$ and $\sigma$ are functions on an open interval $I=(l,r)\subseteq\R$, $\mu:I\to\R$,
$\sigma:I\to(0,\infty)$. The initial condition is $X_0=x_0\in I$ and $B_t$ is a Brownian motion on a
filtered probability space satisfying the usual conditions. In financial applications $X_t$ is a positive
diffusion and $I=(0,\infty)$.

To formulate the main result we introduce the following functions. Fix $x_*\in I$ and let
\begin{equation}\label{eq:G}
G(x)=\int_{x_*}^x\frac{du}{\sigma(u)}
\end{equation}
be a primitive of $1/\sigma$. Since $\sigma>0$, $G$ is strictly increasing and maps $I$ onto an open
interval $J=G(I)$. Let $H=G^{(-1)}:J\to I$ be the inverse. If $\sigma\in C^1(I)$, then $H\in C^2(J)$, with
\begin{equation}\label{eq:Hder}
H'(y)=\sigma(H(y)),\qquad H''(y)=\sigma'(H(y))\,\sigma(H(y)).
\end{equation}
Next introduce
\begin{equation}\label{eq:K}
K(x)=\frac{\mu(x)}{\sigma(x)}-\frac12\,\sigma'(x),\qquad A=K\circ H:J\to\R .
\end{equation}

\begin{theorem}\label{thm:main}
Let $\sigma\in C^1(I)$ with $\sigma>0$, and let $\mu$ be continuous on $I$. Let $0<\tau\le\infty$ be a
predictable stopping time, that is, there are stopping times $\tau_n<\tau$ with $\tau_n\uparrow\tau$, and let
$(U_t)_{0\le t<\tau}$ be an adapted process with $C^1$ paths such that, for $0\le t<\tau$,
\begin{equation}\label{eq:ode}
B_t+U_t\in J,\qquad U_t'=A(B_t+U_t),\qquad U_0=G(x_0).
\end{equation}
Then
\begin{equation}\label{eq:sol}
X_t=H(B_t+U_t),\qquad 0\le t<\tau,
\end{equation}
solves the SDE \eqref{eq:sde} on $[0,\tau)$ with $X_0=x_0$. If $\tau=\infty$ almost surely, the solution is
global.
\end{theorem}

\begin{remark}\label{rem:pred}
Predictability of $\tau$ is needed only to localise inside the half-open interval $[0,\tau)$, on which $Y$
below is defined. It is automatic in the (augmented) Brownian filtration, where every stopping time is
predictable, and for the lifetime $\tau=\zeta$ of Lemma~\ref{lem:ode}.
\end{remark}

\begin{proof}
Put $Y_t=B_t+U_t$ for $0\le t<\tau$. Since $U$ is adapted with $C^1$ paths, it has paths of finite variation on
each $[0,t]$, $t<\tau$; hence $Y$ is a continuous semimartingale on $[0,\tau)$ with values in $J$ and quadratic
variation $\langle Y\rangle_t=t$. Let $J_n$ be compact intervals with $J_n\subset\operatorname{int}J_{n+1}$ and
$\bigcup_nJ_n=J$, let $T_n=\inf\{t<\tau:Y_t\notin\operatorname{int}J_n\}$ ($\inf\emptyset=\tau$), and put
$\rho_n=T_n\wedge\tau_n$. Then $\rho_n<\tau$, so $Y_{\rho_n}$ is defined, and $Y$ stopped at $\rho_n$ takes values
in the compact set $J_n$. Moreover $\rho_n\uparrow\tau$: for $t<\tau$ the set $Y([0,t])$ is compact in $J$, hence
contained in $\operatorname{int}J_n$ for large $n$, so $T_n>t$ eventually. Since $H\in C^2(J)$, It\^o's
formula applies to $H(Y)$ on each $[0,\rho_n]$, and letting $n\to\infty$ it holds on $[0,\tau)$. This gives
\begin{equation}\label{eq:ito}
dX_t=dH(B_t+U_t)=H'(Y_t)\,dB_t+\tfrac12H''(Y_t)\,dt+H'(Y_t)\,dU_t .
\end{equation}
By \eqref{eq:Hder}, $H'(Y_t)=\sigma(H(Y_t))=\sigma(X_t)$, so the diffusion coefficient is correct. Also
$\tfrac12H''(Y_t)=\tfrac12\sigma'(X_t)\sigma(X_t)$. Finally, by the ODE in \eqref{eq:ode},
\begin{align*}
H'(Y_t)\,dU_t&=\sigma(X_t)\,A(Y_t)\,dt=\sigma(X_t)\,K(H(Y_t))\,dt=\sigma(X_t)K(X_t)\,dt\\
&=\Bigl(\mu(X_t)-\tfrac12\sigma(X_t)\sigma'(X_t)\Bigr)dt .
\end{align*}
Adding the two $dt$-terms in \eqref{eq:ito} gives $\mu(X_t)\,dt$. Hence $dX_t=\mu(X_t)\,dt+\sigma(X_t)\,dB_t$.
The initial value is $X_0=H(U_0)=H(G(x_0))=x_0$.
\end{proof}

The hypotheses of Theorem~\ref{thm:main} involve an adapted solution of a random ODE. The next lemma gives
simple conditions under which such a solution exists, is unique, and is adapted.

\begin{lemma}\label{lem:ode}
Let $\sigma\in C^1(I)$ with $\sigma>0$ and $\sigma'$ locally Lipschitz (for instance $\sigma\in C^2(I)$), and
let $\mu$ be locally Lipschitz on $I$. Then $K$ and $A$ are locally Lipschitz, and the following hold.
\begin{enumerate}
\item[(i)] For every continuous path $b:[0,\infty)\to\R$ with $b(0)=0$ the equation
$u'(t)=A(b(t)+u(t))$, $u(0)=G(x_0)$, has a unique maximal solution $u^b$ on an interval $[0,\zeta(b))$,
$0<\zeta(b)\le\infty$, with $b+u^b\in J$. If $\zeta(b)<\infty$, then for every compact subset $C$ of
$D_b=\{(t,u):t\ge0,\ b(t)+u\in J\}$ there is $t_C<\zeta(b)$ with $(t,u^b(t))\notin C$ for $t_C<t<\zeta(b)$.
\item[(ii)] For $t<\zeta(b)$ the value $u^b(t)$, and the event $\{\zeta(b)>t\}$, depend only on $b|_{[0,t]}$.
Regarded as a subset of $C[0,t]$, the set $\{b:\zeta(b)>t\}$ is open for the supremum norm, and
$b\mapsto u^b(t)$ is continuous on it.
\item[(iii)] Consequently $\zeta=\zeta(B)$ is a stopping time of the Brownian filtration
$(\mathcal F^B_t)$, $U_t=u^B(t)$, $t<\zeta$, is adapted with $C^1$ paths, $\zeta$ is predictable, and
Theorem~\ref{thm:main} applies with $\tau=\zeta$. Moreover $X_t=H(B_t+U_t)$ leaves every compact subset of $I$
as $t\uparrow\zeta$ on $\{\zeta<\infty\}$, so $\zeta$ is the lifetime of $X$.
\end{enumerate}
\end{lemma}

\begin{proof}
$1/\sigma$ is $C^1$ and $\sigma'$ is locally Lipschitz by assumption; with $\mu$ locally Lipschitz, products and
sums of locally Lipschitz functions make $K$ locally Lipschitz on $I$. Since $H\in C^1(J)$ is locally Lipschitz and
maps compact subsets of $J$ onto compact subsets of $I$, $A=K\circ H$ is locally Lipschitz on $J$.

(i) Extend $b$ to $\R$ by $b(t)=b(0)=0$ for $t<0$. Then $\tilde D_b=\{(t,u)\in\R^2:b(t)+u\in J\}$ is open, as $b$ is
continuous and $J$ is open, and $D_b=\tilde D_b\cap\{t\ge0\}$. The map $F(t,u)=A(b(t)+u)$ is continuous on
$\tilde D_b$, and it is Lipschitz in $u$ uniformly on each compact $C\subset\tilde D_b$, with the Lipschitz
constant of $A$ on the compact set $\{b(t)+u:(t,u)\in C\}\subset J$. Since $(0,G(x_0))\in\tilde D_b$, the
Picard--Lindel\"of theorem and the extension theorem give a unique maximal solution on $[0,\zeta(b))$ with
$\zeta(b)>0$, whose graph eventually leaves every compact subset of $\tilde D_b$, hence of $D_b$, if
$\zeta(b)<\infty$.

(ii) By uniqueness, the restriction of $u^b$ to $[0,t]$ is the solution of the problem driven by $b|_{[0,t]}$.
Suppose the solution driven by $b|_{[0,t]}$ exists on $[0,t]$ with graph in $D_b$. That graph is compact, so
by (i) the maximal solution cannot end at $t$; it extends past $t$ for every continuous extension of
$b|_{[0,t]}$. Hence $\{\zeta(b)>t\}$ depends only on $b|_{[0,t]}$. Now fix such a $b$. Choose $\varepsilon>0$
such that the closed $2\varepsilon$-neighbourhood $C$ of $\{b(s)+u^b(s):0\le s\le t\}$ is contained in $J$, and let
$L$ be the Lipschitz constant of $A$ on $C$. Let $\|b'-b\|_{\infty,[0,t]}<\eta$ and $w=u^{b'}-u^b$. As long as
$b'+u^{b'}\in C$,
\[
|w'(s)|=|A(b'(s)+u^{b'}(s))-A(b(s)+u^b(s))|\le L\bigl(\eta+|w(s)|\bigr),
\]
so Gronwall's inequality gives $|w(s)|\le\eta Lt\,e^{Lt}$. Choose $\eta$ with $\eta(1+Lte^{Lt})<\varepsilon$.
Then $b'+u^{b'}$ stays within $\varepsilon$ of $b+u^b$, hence inside $C$, and a continuation argument shows that
$u^{b'}$ exists on $[0,t]$ (so $\zeta(b')>t$) with $\sup_{s\le t}|u^{b'}(s)-u^b(s)|\le\eta Lte^{Lt}$. This proves
openness and continuity.

(iii) The map $\omega\mapsto B|_{[0,t]}(\omega)\in C[0,t]$ is $\mathcal F^B_t$-measurable, because the Borel
$\sigma$-field of the supremum norm on $C[0,t]$ is generated by the coordinate maps. By (ii),
$\{\zeta>t\}$ is the preimage of an open set, so $\{\zeta>t\}\in\mathcal F^B_t$, that is,
$\{\zeta\le t\}\in\mathcal F^B_t$ for every $t$, and $\zeta$ is a stopping time. (The augmentation is needed
only to discard the null set on which $B$ is not continuous or $B_0\neq0$.) Likewise
$U_t\mathbf 1_{\{t<\zeta\}}$ is $\mathcal F^B_t$-measurable, as $b\mapsto u^b(t)$ is continuous on an open set, so
$U$ is adapted; its paths are $C^1$ by construction. Since $B$ is a Brownian motion for any filtration
satisfying the usual conditions that contains $(\mathcal F^B_t)$, adaptedness carries over to such filtrations.

Next, suppose $\zeta<\infty$ and that $Y=B+U$ does not eventually leave some compact $[\alpha,\beta]\subset J$;
then $Y_{t_k}\in[\alpha,\beta]$ for some $t_k\uparrow\zeta$. As $B$ is bounded on $[0,\zeta]$, the points
$(t_k,U_{t_k})$ lie in $\{(t,u):0\le t\le\zeta,\ B_t+u\in[\alpha,\beta]\}$, a compact subset of $D_B$. This
contradicts (i). Hence $Y_t$ eventually leaves every compact subset of $J$, and since $H$ is a homeomorphism
of $J$ onto $I$, $X_t=H(Y_t)$ eventually leaves every compact subset of $I$.

Finally, let $I_n$ be compact intervals increasing to $I$ with $x_0\in\operatorname{int}I_1$, and let
$S_n=\inf\{t<\zeta:X_t\notin\operatorname{int}I_n\}\wedge n$ ($\inf\emptyset=\zeta$). By what was just shown,
$S_n<\zeta$, also on $\{\zeta<\infty\}$, and $S_n\uparrow\zeta$. So $\zeta$ is announced by $(S_n)$, hence
predictable, and Theorem~\ref{thm:main} applies with $\tau=\zeta$.
\end{proof}

\begin{remark}\label{rem:unique}
Under the assumptions of Lemma~\ref{lem:ode} the coefficients of \eqref{eq:sde} are locally Lipschitz, so
pathwise uniqueness holds up to the exit time from $I$ (see e.g.\ Karatzas and Shreve (1991), Section~5.2).
Thus $X=H(B+U)$ is the unique strong solution up to its lifetime $\zeta$.
\end{remark}

The case of unit diffusion coefficient is especially simple.

\begin{corollary}\label{cor:unit}
Let $\mu$ be locally Lipschitz on $\R$. A solution to the SDE
\begin{equation}\label{eq:unit}
dX_t=\mu(X_t)\,dt+dB_t
\end{equation}
is given by
\begin{equation}\label{eq:unitsol}
X_t=B_t+U_t,
\end{equation}
where $U_t$ is the (unique, adapted) solution of the ordinary differential equation
\begin{equation}\label{eq:unitode}
U_t'=\mu(B_t+U_t),\qquad U_0=x_0 .
\end{equation}
It exists for all $t\ge0$ if, for instance, $\mu$ has linear growth.
\end{corollary}

\begin{proof}
This is Theorem~\ref{thm:main} with $\sigma\equiv1$, where $G=H=\mathrm{id}$, $K=\mu$. It also has a
one-line proof:
\[
dX_t=dB_t+dU_t=dB_t+U_t'\,dt=dB_t+\mu(B_t+U_t)\,dt=dB_t+\mu(X_t)\,dt .
\]
Under linear growth, $|U_t'|\le c(1+|B_t|+|U_t|)$ and Gronwall's inequality rules out explosion.
\end{proof}

See also Corollary~IV.3.3 in Krylov (1995).

\begin{remark}\label{rem:adapt}
In general a solution of the ordinary differential equation \eqref{eq:ode} for a fixed $\omega$ need not be
unique, nor measurable in $\omega$, let alone adapted; Lemma~\ref{lem:ode} gives sufficient conditions.
Chitashvili and Toronjadze (1981) consider SDEs more general than \eqref{eq:unit}, with a time-dependent
drift coefficient. They give a complete structure of generally non-adapted solutions.
\end{remark}

\begin{remark}\label{rem:ds}
Theorem~\ref{thm:main} is the It\^o-form version of the Doss--Sussmann representation (Doss 1977; Sussmann
1978) combined with the Lamperti transformation (Lamperti 1964). Writing \eqref{eq:sde} in Stratonovich form,
$dX_t=b(X_t)\,dt+\sigma(X_t)\circ dB_t$ with $b=\mu-\frac12\sigma\sigma'$, we see that $K=b/\sigma$, so $U'=K(X)$
is the Stratonovich drift measured in the units in which the noise has unit size, and $G$ is the Lamperti
transform: $G(X_t)=G(x_0)+B_t+\int_0^tK(X_s)\,ds$. The map $\psi(u,y)=H(G(y)+u)$ is the flow of the vector field
$\sigma\,\partial_x$, and \eqref{eq:sol} is $X_t=\psi(B_t,Y_t)$ with $Y_t=H(U_t)$.
\end{remark}

\section{Simulation of solutions}\label{sec:sim}

Here we use Theorem~\ref{thm:main} to simulate the solutions. Rewrite the equations \eqref{eq:ode} and
\eqref{eq:sol} as
\begin{align}
U_t'&=K(X_t), \label{eq:sim1}\\
X_t&=H(B_t+U_t). \label{eq:sim2}
\end{align}
We suggest the following scheme. Let $t_i$, $i=0,\dots,n$, be a partition of $[0,T]$ with $t_{i+1}-t_i=\delta$.
Starting from $X_0=x_0$ and $U_0=G(x_0)$ we take
\[
\bar U(t_1)=U(t_0)+K(x_0)\delta,\qquad \bar X(t_1)=H(\bar U(t_1)+B(t_1)).
\]
More generally, having computed $\bar U(t_i)$ and $\bar X(t_i)$ we compute
\begin{align}
\bar U(t_{i+1})&=\bar U(t_i)+K(\bar X(t_i))\,\delta, \label{eq:sch1}\\
\bar X(t_{i+1})&=H\bigl(B(t_{i+1})+\bar U(t_{i+1})\bigr), \label{eq:sch2}
\end{align}
$i=0,\dots,n-1$. Bars indicate simulated approximations. The following remarks explain when the suggested
scheme is preferable to the classical Euler--Maruyama scheme.

\begin{remark}\label{rem:em}
If $\sigma=1$ then the above simulation method is identical to the Euler--Maruyama scheme: here $K=\mu$,
$H=\mathrm{id}$, and \eqref{eq:sch1}--\eqref{eq:sch2} give
$\bar X(t_{i+1})=\bar X(t_i)+\mu(\bar X(t_i))\delta+B(t_{i+1})-B(t_i)$.
The function $G$ gives the transformation of the general case to the unit diffusion. There are clear
advantages when $H=G^{(-1)}$ is positive. When simulating solutions of \eqref{eq:sde} using the
Euler--Maruyama scheme it is possible to obtain negative values even though the exact solution is positive.
This can occur because near zero the stochastic contribution is proportional to $B_{t+\delta}-B_t$, which is
of order $\sqrt\delta$, and for small $\delta$ it is much greater than the drift contribution, which is
proportional to $\delta$. The suggested scheme \eqref{eq:sch2} clearly returns positive values whenever $H$
is positive.
\end{remark}

\begin{remark}\label{rem:domain}
Formulas \eqref{eq:sch1}--\eqref{eq:sch2} require $B(t_{i+1})+\bar U(t_{i+1})$ to lie in the domain $J=G(I)$ of
$H$, or an extension of $H$ beyond $J$. In the example of Section~\ref{sec:cir}, $H(y)=(\sigma y/2)^2$ is
defined, and positive, on all of $\R$ (see Remark~\ref{rem:cirw}).
\end{remark}

\section{Application to finance}\label{sec:cir}

To illustrate the method, we choose a model that admits a closed form solution and compare the exact
solution and its approximation. Consider the CKLS (CIR) model (Chan et al.\ 1992) with drift
$\mu(x)=a+\mu x$ and $\sigma(x)=\sigma\sqrt x$, where $a,\mu$ and $\sigma>0$ are constants:
\[
dX_t=(a+\mu X_t)\,dt+\sigma\sqrt{X_t}\,dB_t .
\]
Here $I=J=(0,\infty)$,
\[
G(x)=\frac2\sigma\sqrt x,\qquad H(y)=\Bigl(\frac{\sigma y}2\Bigr)^2,\qquad
K(x)=\frac{a+\mu x}{\sigma\sqrt x}-\frac{\sigma}{4\sqrt x}=\frac{a-\sigma^2/4}{\sigma\sqrt x}+\frac\mu\sigma\sqrt x .
\]
We show below that for $a=\sigma^2/4$ we have a closed form solution; we do not have one for other values of
$a$. In the general case we still have the advantage of this approach, as $X_t$ is always positive in
simulations.

If $a=\sigma^2/4$ then
\[
K(x)=\frac\mu\sigma\sqrt x .
\]
Thus
\[
X_t=H(B_t+U_t)=\frac{\sigma^2}4\,(B_t+U_t)^2,\qquad
U_t'=K(H(B_t+U_t))=\frac\mu2\,(B_t+U_t),
\]
as long as $B_t+U_t>0$. This is a linear equation for $U_t$, which we can solve by multiplying both sides by
$e^{-\mu t/2}$:
\begin{equation}\label{eq:U1}
U_t=U_0e^{\mu t/2}+\frac\mu2e^{\mu t/2}\int_0^te^{-\mu s/2}B_s\,ds,\qquad U_0=\frac2\sigma\sqrt{x_0}.
\end{equation}
Using integration by parts we obtain
\begin{equation}\label{eq:U2}
U_t=\frac2\sigma\sqrt{x_0}\,e^{\mu t/2}+e^{\mu t/2}\int_0^te^{-\mu s/2}\,dB_s-B_t .
\end{equation}
Hence
\begin{equation}\label{eq:Xcir}
X_t=\frac{\sigma^2}4e^{\mu t}\Bigl(\frac2\sigma\sqrt{x_0}+\int_0^te^{-\mu s/2}\,dB_s\Bigr)^2 .
\end{equation}

\begin{remark}\label{rem:cirw}
For $a=\sigma^2/4$ we have $2a<\sigma^2$, so the boundary $0$ is attainable and $B+U$ can reach zero. Put
$Z_t=B_t+U_t=e^{\mu t/2}\bigl(\frac2\sigma\sqrt{x_0}+\int_0^te^{-\mu s/2}dB_s\bigr)$, so that
$X_t=\frac{\sigma^2}4Z_t^2$ and $dZ_t=\frac\mu2Z_t\,dt+dB_t$. It\^o's formula gives
\[
dX_t=\Bigl(\frac{\sigma^2}4+\mu X_t\Bigr)dt+\sigma\sqrt{X_t}\,\sgn(Z_t)\,dB_t ,
\]
with $\sgn(0)=1$. By L\'evy's characterisation $W_t=\int_0^t\sgn(Z_s)\,dB_s$ is a Brownian motion, so
\eqref{eq:Xcir} solves the CIR equation with $a=\sigma^2/4$ driven by $W$. By pathwise uniqueness for the CIR
equation (Yamada--Watanabe; see Karatzas and Shreve (1991), Section~5.2) it is the unique strong solution
driven by $W$. Up to the first time $T_0$ at which $Z$ (equivalently $X$) vanishes, $\sgn(Z)=1$ and $W=B$, so
there Theorem~\ref{thm:main} applies literally with $\tau=T_0$. After $T_0$ the formula \eqref{eq:Xcir}
continues the solution with $H$ extended to $\R$ by $H(y)=(\sigma y/2)^2$. In law, $X$ is a squared
Ornstein--Uhlenbeck process: in the scaling $X=\frac{\sigma^2}4Y$, $Y$ has squared-Bessel dimension
$4a/\sigma^2=1$.
\end{remark}

\begin{remark}\label{rem:bell}
Closed form solutions for this model and a more general one with $\sigma(x)=\sigma x^p$ are given in Bell and
Stelljes (2008), who used Stratonovich SDEs and the method of variation of constants. The case
$\sigma(x)=\sigma x^p$ is easily solved by the method given here as well. The solution of the CIR model as a
time-changed Bessel process is well known, e.g.\ Delbaen and Shirakawa (1996), Go\"ing-Jaeschke and Yor (2003).
\end{remark}

Using \eqref{eq:Xcir} we obtain the exact solution at the grid points $t_i=i\delta$, $i=0,1,\dots,n$, by the
recurrence
\begin{equation}\label{eq:rec}
X_{t_{i+1}}\overset{d}{=}\frac{\sigma^2}4e^{\mu\delta}\Bigl(\frac2\sigma\sqrt{X_{t_i}}+Y_{i+1}\Bigr)^2,
\end{equation}
where
\begin{equation}\label{eq:Y}
Y_{i+1}=\int_{t_i}^{t_{i+1}}e^{-\mu(s-t_i)/2}\,dB_s .
\end{equation}
Indeed $Z_{t_{i+1}}=e^{\mu\delta/2}(Z_{t_i}+Y_{i+1})$, with $Y_{i+1}$ independent of the past, and $Z_{t_i}=\pm\frac2\sigma\sqrt{X_{t_i}}$;
since $Y_{i+1}$ is symmetric, the sign does not affect the law of the square. Note that $Y_{i+1}$ has a normal
distribution,
\[
Y_{i+1}\sim N\Bigl(0,\int_0^\delta e^{-\mu u}\,du\Bigr)\sim \xi_i\Bigl(\frac{1-e^{-\mu\delta}}\mu\Bigr)^{1/2},
\]
where $\xi_i$ are $N(0,1)$, all independent. (The integrand in \eqref{eq:Y} is measured from $t_i$, so the variance does not depend on $i$.)

\begin{figure}[ht]
\centering
\includegraphics[width=\textwidth]{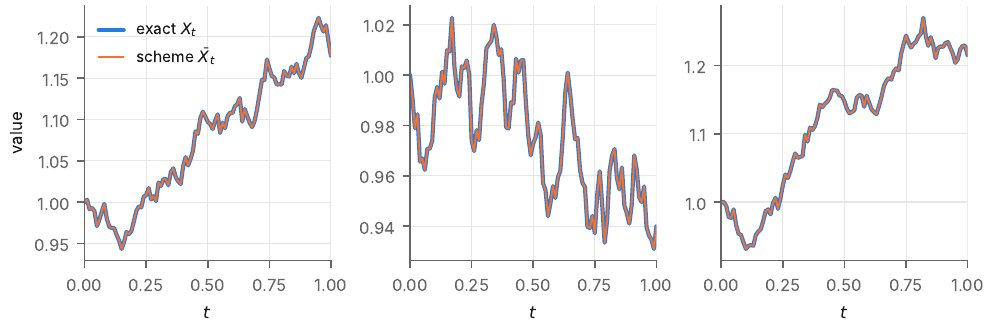}
\caption{Three runs of the exact solution $X_t$ (thick line) and its approximation $\bar X_t$ (thin line),
computed on the same Brownian path; $\mu=\sigma=0.1$, $a=\sigma^2/4$, $x_0=1$, $\delta=0.01$.}
\label{fig:runs}
\end{figure}

The values $X_{t_i}$ are graphed in Figure~\ref{fig:runs}, together with the approximate simulated values
$\bar X(t_i)$, $i=0,1,\dots,n$, computed by our scheme \eqref{eq:sch1}--\eqref{eq:sch2}:
\[
\bar U(t_0)=\frac2\sigma\sqrt{x_0},\qquad
\bar U(t_{i+1})=\bar U(t_i)+\frac\mu\sigma\sqrt{\bar X(t_i)}\,\delta,\qquad
\bar X(t_{i+1})=\frac{\sigma^2}4\bigl(B(t_{i+1})+\bar U(t_{i+1})\bigr)^2 .
\]
The values of the parameters used are $\mu=\sigma=0.1$ ($a=\sigma^2/4$), $x_0=1$, $\delta=0.01$ and $T=1$.
In Figure~\ref{fig:runs} the exact solution is computed on the \emph{same} Brownian path: the Brownian
motion is simulated on a grid $200$ times finer than the scheme's grid, and the It\^o integral in
\eqref{eq:Xcir} is approximated by its left-point sums there. We exhibit three runs. The pictures show close
agreement. In a Monte Carlo check with $2000$ paths the mean absolute difference between the exact solution and
the scheme at the grid points was at most $3.6\times10^{-5}$.

\section*{Acknowledgments}
We are grateful to the referee for comments and for pointing out the reference Chitashvili and Toronjadze
(1981). This research was supported by the Australian Research Council Grant DP0881011.


\begin{thebibliography}{99}

\bibitem{albin} Albin, J.~M.~P., Astrup Jensen, B., Muszta, A., and Richter, M. (2006).
On volatility induced stationarity for stochastic differential equations.
D-CAF Working Paper No.~10, Copenhagen Business School.

\bibitem{bibby} Bibby, B.~M. and S{\o}rensen, M. (1997). A hyperbolic diffusion model for stock prices.
\emph{Finance and Stochastics} \textbf{1}, 25--41.

\bibitem{bell} Bell, D. and Stelljes, S. (2008). Arbitrage-free options pricing models. \emph{Journal of the
Australian Mathematical Society}    87(2):145-152

\bibitem{chan} Chan, K., Karolyi, G., Longstaff, F., and Sanders, A. (1992). An empirical comparison of
alternative models of the short term interest rate. \emph{Journal of Finance} \textbf{47}, 1209--1227.

\bibitem{chit} Chitashvili, R.~J. and Toronjadze, T.~A. (1981). On one-dimensional stochastic differential
equations with unit diffusion coefficient. Structure of solutions. \emph{Stochastics} \textbf{4}, 281--315.

\bibitem{cir} Cox, J., Ingersoll, J., and Ross, S. (1985). A theory of the term structure of interest rates.
\emph{Econometrica} \textbf{53}, 385--408.

\bibitem{delbaen} Delbaen, F. and Shirakawa, H. (1996). A note on option pricing for the constant elasticity
of variance model. \emph{Asia-Pacific Financial Markets} \textbf{9}, 85--99.

\bibitem{doss} Doss, H. (1977). Liens entre \'equations diff\'erentielles stochastiques et ordinaires.
\emph{Annales de l'Institut Henri Poincar\'e, Section B} \textbf{13}, 99--125.

\bibitem{going} Go\"ing-Jaeschke, A. and Yor, M. (2003). A survey and some generalizations of Bessel
processes. \emph{Bernoulli} \textbf{9}(2), 313--349.

\bibitem{ks} Karatzas, I. and Shreve, S.~E. (1991). \emph{Brownian Motion and Stochastic Calculus}, 2nd ed.
Springer, New York.

\bibitem{klebaner} Klebaner, F.~C. (2005). \emph{Introduction to Stochastic Calculus with Applications},
2nd ed. Imperial College Press, London.

\bibitem{kloeden} Kloeden, P. and Platen, E. (2000). \emph{Numerical Solution of Stochastic Differential
Equations}. Springer, New York.

\bibitem{krylov} Krylov, N.~V. (1995). \emph{Introduction to the Theory of Diffusion Processes}. American
Mathematical Society, Providence, RI.

\bibitem{lamperti} Lamperti, J. (1964). A simple construction of certain diffusion processes. \emph{Journal of
Mathematics of Kyoto University} \textbf{4}, 161--170.

\bibitem{rw} Rogers, L.~C.~G. and Williams, D. (2000). \emph{Diffusions, Markov Processes and Martingales,
Volume 2: It\^o Calculus}. Cambridge University Press, Cambridge.

\bibitem{suss} Sussmann, H.~J. (1978). On the gap between deterministic and stochastic ordinary differential
equations. \emph{Annals of Probability} \textbf{6}, 19--41.

\end{thebibliography}
\end{document}